\documentclass[a4paper, 12pt, reqno]{amsart}

\usepackage[english]{babel}

\usepackage{amsfonts, amsmath, amssymb, amsthm}

\usepackage[hidelinks]{hyperref}

\advance\hoffset-20mm
\advance\textwidth40mm

\newcommand{\bb}{\mathbb}

\newcommand{\Ga}{\bb{G}_\mathrm{a}}

\newcommand{\insertText}[2][]{%
    \ifthenelse{\isempty{#1}}{%
        \quad \text{#2} \quad%
    }{%
        #1 \text{#2} #1%
    }%
}

\newcommand{\KK}{
    \mathbb{K}
}

\newcommand{\A}{
    \mathbb{A}
}

\newcommand{\Aut}{
    \mathrm{Aut}
}

\newcommand{\restrict}[2]{
    \left.
    \kern-\nulldelimiterspace{#1}
    \right|_{#2}
}

\newcommand{\C}{\mathbb C}
\renewcommand{\A}{\mathbb A}
\newcommand{\G}{\mathbb G}
\newcommand{\Z}{\mathbb Z}

\newtheorem{counter}{}[section]

\theoremstyle{definition}

\theoremstyle{plain}

\newtheorem{lemm}[counter]{Lemma}

\newtheorem{theor}[counter]{Theorem}

\theoremstyle{remark}

\DeclareUnicodeCharacter{2011}{\mbox{-}}
\AtBeginDocument{\NewCommandCopy{\OriginalCite}{\cite}
  \RenewDocumentCommand{\cite}{o m}{\IfBlankTF{#2}{\OriginalCite{KR}}{%
    \IfNoValueTF{#1}{\OriginalCite{#2}}{\OriginalCite[#1]{#2}}}}}

\begin{document}

%%%%%%%%%%%%%%%%%%%%%%%%%%%%%%

\date{}
\title{Algebraic families of non-conjugate maximal tori}

\author[]{Sergei Gaifullin}
\address{HSE University, Faculty of Computer Science, Pokrovsky Boulevard 11, Moscow, 109028, Russia,
\linebreak
Lomonosov Moscow State University, Leninskie gory, 1, Moscow, 119991, Russia}
\email{sgayf@yandex.ru}

\thanks{The research was supported by the Russian Science Foundation, grant No. 25-21-00277. }


\maketitle

\begin{abstract}
    We introduce a seria of smooth affine threefolds $X_r$ such that the variety $X_r$ admits $r$-parameter family of conjugacy classes of maximal tori in automorphism group. 
\end{abstract}

\section{Introduction}

Let $\KK$ be an algebraically closed field of characteristic zero.  Consider an affine algebraic variety $X$ over $\KK$ and denote by $\Aut(X)$ the group of regular automorphisms of $X$. We are interesting in maximal tori in $\Aut(X)$, i.e. algebraic subrgoups in $\Aut(X)$ isomorphic to~$(\KK^\times)^n$ that can not be included in a larger one. It is well known that all maximal tori in an algebraic group are conjugate. A natural question whether it is true for maximal tori in $\Aut(X)$ and if no, then how many non-conjugate tori in $\Aut(X)$?

For some classes of varieties it is known that there exists a unique conjugacy class of maximal tori in $\Aut(X)$. For example, it is proved in~\cite[Theorem~1]{AG} that for rigid varieties, i.e. varieties without non-trivial $\Ga$-actions, there exist a unique maximal torus in $\Aut(X)$. In particular, this torus is a normal subgroup in $\Aut(X)$. Let us recall that a variety is called {\it semi-rigid} if all non-trivial $\Ga$-actions have coinciding invariants. In~\cite[Theorem~1.3]{PR} it is proved that a semi-rigid variety has a unique conjugacy class of maximal tori. (See also~\cite{FZ} for the initial idea.) A result due to Białynicki-Birula implies that any $n$-dimensional and $n-1$-dimensional torus in $\Aut(\A^n)$ is conjugated to a linear one. By Koras-Russell result~\cite{}, any one-dimensional torus in $\Aut(\mathbb{A}^3)$ is conjugated to a linear one. This implies that $\Aut(\A^n)$ has unique conjugacy class of maximal tori if $n\leq 3$. 

In the same time it is known that there are varieties with many conjugacy classes of maximal tori. Danielewski constructed countably many pairwise non-conjugate two-dimensional tori on $\{xy=z(z-1)\}\times\A^1$, which admits no rank-three torus. He also obtained infinitely many maximal-torus classes on $\mathrm{SL}_2\times\A^1$; see~\cite{Dan,KZ}. Gaifullin and Petrov obtain countably many non-conjugate maximal tori on cylinders over a broader class of varieties and exhibit maximal tori of different dimensions on one variety \cite{GP}. It is worth to mention that since AI obtained a counterexample to Zariski cancellation problem in dimension $\geq 4$, we have mre than one conjugacy class of maximal tori in $\A^n$ for $n\geq 5$. The problem whether $\Aut(\A^4)$ has unique conjugacy class of maximal tori is open.  

The situation in the case of smooth surfaces has been fully studied. 
Demushkin's theorem gives one conjugacy class of full-dimensional tori on an affine toric variety \cite{BH}. For a normal affine toric surface, every one-dimensional torus is conjugate into the big torus \cite{FZ}. Thus there is one conjugacy class of maximal tori.
On a nontoric surface every nontrivial torus has rank one and is maximal. The following counts concern subgroups up to conjugacy in the full automorphism group \cite{FKZ,KPZ}.
\begin{itemize}
\item A Danilov--Gizatullin surface of index $e\ge4$ has exactly $\lfloor e/2\rfloor$ classes. The $e-1$ oriented actions are indexed by $j=1,\ldots,e-1$; inversion identifies $j$ with $e-j$.
\item On special Gizatullin surfaces, Flenner, Kaliman and Zaidenberg obtain a one-parameter family in type I and a two-parameter family in type II, up to conjugacy and inversion \cite[Theorem 1.0.5]{FKZ}. 
\item For the remaining smooth nontoric affine surfaces admitting a multiplicative group action, the bound in \cite[Theorem 5.5]{KPZ} is at most two classes. 
\end{itemize}

To summarize the above, in literature there are affine algebraic varieties with finitely many, countable many, one-parameter family and two-parameter family of conjugacy classes of maximal tori.

In this paper for each positive integer $r$ we construct a smooth threefold $X_r$ such that $\Aut(X_r)$ has at least $r$-parameter family of conjugacy classes of maximal tori.
More precisely, the main theorem of this paper is the following.

 By algebraic family of $T$-actions over $U$ we mean 
a morphism
\[
\alpha\colon T\times X_r\times U\longrightarrow X_r\times U
\]
preserving the coordinate \(U\), i.e.
\[
\alpha(t,p, u)
=\bigl(\alpha_{u}(t),p),\, u\bigr),
\]
and satisfying the usual axioms of action.

\begin{theor}\label{main}
Fix $r\ge1$ and put $d=4+2r$. Choose any monic squarefree polynomial $P$ of degree $d$, and set
\[
 X_r=\{x^2y=P(z)\}\times\A^1.
\]
There exists a nonempty principal open $U_r\subset\A^r$ with the following property. For every integer $n\ge1$ there is an algebraic family of effective rank-two torus actions on $X_r$ over $U_r$. Their images $T_{n,\mathbf u}$ in $\Aut(X_r)$  are maximal, and
\[
 T_{n,\mathbf u}\text{ is conjugate to }T_{m,\mathbf v}
 \quad\Longleftrightarrow\quad n=m\ \text{ and }\  u= v.
\]
\end{theor}

In particular $\mathbb N_{>0}\times U_r(\C)$ injects into the set of conjugacy classes. The integer $r$ can grow while the dimension of the variety stays equal to three. 

\subsection*{AI use statement}

This paper is the product of a series of conversations with ChatGPT-6.2 Astra, which helped shape the ideas, structure, and presentation. The author(s) reviewed and verified all mathematical claims and assumes full responsibility for the content

\section{Configurations on the affine line}

Throughout the proof, $\mathbf u=(u_1,\ldots,u_r)$ and $\mathbf v$ denote points of the parameter space over~$\KK$. For an affine variety $U$, write $\KK[U]$ for its algebra of regular functions. Fix \(S=\{0,1,2,4\}\) and pairwise distinct positive integers
\(c_1,\ldots,c_r>4\). Set
\[
S_{\mathbf u}=S\cup\bigcup_{i=1}^r\{u_i,u_i+c_i\},\qquad d=4+2r.
\]

In the displayed order, denote the $d$ entries by
\[
 (a_1,\ldots,a_d)=(0,1,2,4,u_1,u_1+c_1,\ldots,u_r,u_r+c_r).
\]
These are regular functions on $\A^r$. For each parameter $\mathbf u$ define
\[
 P_{\mathbf u}(z)=\prod_{j=1}^d\bigl(z-a_j(\mathbf u)\bigr)\in\KK[z].
\]
By the \emph{roots} at $\mathbf u$ we mean the values $a_j(\mathbf u)$,
that is, the zeros of $P_{\mathbf u}$ in $\KK$. Their underlying set is
$S_{\mathbf u}$. The lemma below selects parameters for which all $d$ roots are distinct.

\begin{lemm}\label{conf}
There is a nonempty principal open subset \(U_r\subseteq\A^r\) on which
the \(d\) displayed roots are distinct and such that
\(S_{\mathbf v}\) and \(S_{\mathbf u}\) are affinely equivalent
only if \(\mathbf v=\mathbf u\).
\end{lemm}

\begin{proof}
View the \(d\) displayed entries as labeled affine-linear functions
on \(\A^r\). Excluding the equalities of two distinct entries ensures
that the evaluated roots are distinct. For each \(i\), exclude every
equality \(b-a=c_i\) between two labeled entries other than the intended
pair \((a,b)=(u_i,u_i+c_i)\). None of these excluded equalities is
identical. Differences between constant entries have absolute value
at most \(4\), differences within a moving pair are \(\pm c_j\), and
every other difference involving a moving entry is nonconstant.

Next consider a four-element subset of labels other than the four
constant labels, and a bijection from \(S\) to these four labels.
Write the corresponding affine-linear functions as
\(b_0,b_1,b_2,b_4\), indexed by their preimages in \(S\). On the
distinct-root locus the bijection is induced by an affine map exactly
when
\[
b_2-b_0=2(b_1-b_0),\qquad b_4-b_0=4(b_1-b_0).
\]
At least one of these equalities is nonidentical. Indeed, choose a
moving parameter that occurs in the four labels. It occurs at most
twice. The images of two distinct elements of \(S\) are therefore
independent of that parameter. Those two images determine the
coefficients of any affine map, whereas at least one of the other
images depends on that parameter. For each such bijection remove the
zero locus of one nonzero polynomial from the two displayed linear
equations. Together with the earlier exclusions, this amounts to
requiring a finite product of nonzero polynomials to be nonzero.
The resulting principal open subset is nonempty.

On \(U_r\) the only four-point subset affinely equivalent to \(S\) is
\(S\) itself. Any affine equivalence from \(S_{\mathbf v}\) to
\(S_{\mathbf u}\) must preserve \(S\). An affine map preserving \(S\) has rational coefficients, since its values at $0$ and $1$ are rational. Use the usual ordering of $\mathbb Q$ on these four points. An increasing affine map preserving a finite ordered set
fixes it pointwise. A decreasing one must exchange \(0\) and \(4\) and
is therefore \(z\mapsto4-z\), which sends \(1\) to \(3\). Hence the
equivalence is the identity. The unique ordered pair of difference
\(c_i\) now recovers \(u_i\) as its first entry for each \(i\).
\end{proof}

\section{Cylinder isomorphisms over the parameter space}

Fix an integer $n\ge1$ and let $U_r$ be the open subset from Lemma~\ref{conf}.
Restricting the functions $a_1,\ldots,a_d$ to $U_r$ gives elements of $\KK[U_r]$.
The product $\prod_{j=1}^d(z-a_j)$ belongs to $\KK[U_r][z]$ and specializes
to $P_{\mathbf u}(z)$ at $\mathbf u$. It defines the affine variety
\[
\mathcal D_n=\{x^ny=P_{\mathbf u}(z)\}\subset\A^3\times U_r.
\]
The projection to $U_r$ has fibers \(D_{n,\mathbf u}\), which are smooth. When \(x\neq0\) the partial
derivative with respect to \(y\) is nonzero. When \(x=0\), the value
of \(z\) is a simple root and the derivative with respect to \(z\)
is nonzero. Each fiber is irreducible since the equation is primitive
as a polynomial in \(y\) over \(\KK[x,z]\) and is linear and irreducible
over its fraction field.

Let \(B_d\) be the line with \(d\) origins, formed from \(d\) copies
of \(\A^1_x\) by identifying their punctured lines by the identity.
We allow this base to be nonseparated. We describe \(\mathcal D_n\) as an additive torsor over \(B_d\times U_r\).
In \(\mathcal D_n\), remove all the components of \(x=0\) except the
one with \(z=a_i(\mathbf u)\), and denote the resulting open subset by
\(V_i\). On \(V_i\) the function
\[
s_i=\frac{z-a_i(\mathbf u)}{x^n}
\]
is regular. To see this near \(x=0\), put
\(P_i(\mathbf u,z)=\prod_{j\ne i}(z-a_j(\mathbf u))\).
The equality \(s_i=y/P_i(\mathbf u,z)\) expresses it regularly
there, since root differences are units on \(U_r\).
The chart \(V_i\) is isomorphic to \(\A^2_{x,s_i}\times U_r\);
the inverse of the coordinate map is given by
\[
 z=a_i(\mathbf u)+x^ns_i,\qquad y=s_iP_i(\mathbf u,z).
\]
The images of these formulas at \(x=0\) are on the specified
component because \(P_i(\mathbf u,a_i(\mathbf u))\) is invertible.
For \(i\ne j\) the overlap is \(x\ne0\), where
\[
s_j=s_i+\frac{a_i(\mathbf u)-a_j(\mathbf u)}{x^n}.
\]
The maps given by \(x\) glue to a morphism to \(B_d\times U_r\).
The transition maps are translations, so the local translations
by \(\Ga\) glue to a torsor action.

Let $D=\{x^2y=P(z)\}$, so that $X_r=D\times\A^1$ as in Theorem~\ref{main}. Choose an ordering of the $d$ distinct roots of the fixed polynomial $P$. The same chart computation with exponent two and constant roots makes it an additive torsor over \(B_d\).
Label the origins of the torsor \(D\times U_r\to B_d\times U_r\)
by this ordering. Form
\[
 W=\mathcal D_n\times_{B_d\times U_r}(D\times U_r).
\]
Each projection is a \(\Ga\)-torsor, obtained by pulling back
the other factor's torsor. Both targets are affine. A Zariski
locally trivial additive torsor on an affine variety is trivial:
its translation cocycle is a class in the first cohomology group of the structure sheaf on its base, which
vanishes by affineness. Trivializing each projection gives an
isomorphism over \(U_r\)
\begin{equation}\label{isom}
 \mathcal D_n\times\A^1_w \ \simeq\ X_r\times U_r.
\end{equation}
This is the fiber-product construction for Danielewski surfaces
\cite{MP}, applied here to the entire parameter space. In
particular one choice of the two trivializations suffices to
identify all cylinders in the family.

\section{The torus actions}

Write $T=(\KK^\times)^2$ and let $t=(\lambda,\mu)\in T$. The diagonal action on the family of cylinders is
\[
 t\cdot(x,y,z,w,\mathbf u)
 =(\lambda x,\lambda^{-n}y,z,\mu w,\mathbf u).
\]
It preserves the equation and is effective on each fiber. Let $\Phi_n$ denote the isomorphism in \eqref{isom}, directed from the family of cylinders to $X_r\times U_r$. Transport of this action gives the morphism
\[
 \alpha(t,p,\mathbf u)
 =\bigl(\Phi_{n,\mathbf u}(t\cdot\Phi_{n,\mathbf u}^{-1}(p)),\mathbf u\bigr).
\]
Here $\Phi_{n,\mathbf u}$ is the restriction to the fiber over $\mathbf u$. For fixed $n,\mathbf u$, the image of $T$ is the subgroup $T_{n,\mathbf u}$ of the introduction. We record the weights of coordinate functions using pullback by $p\mapsto t\cdot p$.

\subsection{Maximality}
Before transport, the fixed locus in the cylinder over a fiber is
the set
\[
  x=y=w=0,\qquad z\in S_{\mathbf u}.
\]
It consists of \(d\) points. A strictly larger torus containing the
given one would have dimension at least three. An effective torus
action on an irreducible variety has trivial stabilizer on a dense
open subset: in the affine case one may take all the elements of a
finite set of homogeneous algebra generators to be nonzero, and
their characters generate the character lattice by effectivity.
Consequently a larger torus here would have dimension three and an
open orbit.

A normal affine variety with an effective torus action and an open
orbit is affine toric for that action. Such a variety has at most
one fixed point of the full torus. Indeed its coordinate algebra
is the semigroup algebra of an affine monoid of characters, and
a fixed point must assign zero to every nonzero character monomial
and one to the constant monomial. But a larger torus centralizes
the given torus and hence preserves its finite fixed locus.
Connectedness forces it to fix each of those points, contradicting
\(d>1\). This proves maximality. The linearization theorem for tori of codimension
one in affine space mentioned in the introduction is due to
Bia\l{}ynicki-Birula~\cite{BB}.

\subsection{Isolated semi-invariants and nonconjugacy}
For the fiber at $\mathbf u$, write
\[
 A_{n,\mathbf u}=\KK[D_{n,\mathbf u}\times\A^1]=\KK[x,y,z,w]/(x^ny-P_{\mathbf u}(z)).
\]
For a weight \((\ell,k)\in\Z^2\) with \(k\geq0\) there is a unique
pair of nonnegative integers \(a,b\) satisfying \(a-nb=\ell\) and
\(a<n\) whenever \(b>0\). Reduction using \(x^ny=P_{\mathbf u}(z)\)
gives
\begin{equation}\label{weightspace}
 (A_{n,\mathbf u})_{(\ell,k)}=\KK[z]\,x^ay^bw^k.
\end{equation}
Indeed reduction lowers the exponents of \(x\) and \(y\) by \(n\)
and \(1\) at each step until the stated pair is reached. The
monomial is nonzero in the domain \(A_{n,\mathbf u}\). There are
no nonzero weight spaces for \(k<0\).
In particular, the invariant algebra is precisely \(\KK[z]\).

We use the definition of Borovik and Gaifullin \cite[Section 3]{BG}.
An irreducible semi-invariant is isolated if a linear functional
on the rational character space is positive on its weight and
nonpositive on the weights of all irreducible semi-invariants
outside its association class. Association means multiplication by
a unit.

All units of \(A_{n,\mathbf u}\) are constant. To see this, localize
at \(x\), obtaining \(\KK[x^{\pm1},z,w]\), whose units are \(c x^j\)
with \(c\in\KK^\times\) and \(j\in\Z\). Since \(x\) vanishes at
points on the cylinder, such a monomial and its inverse can
both belong to \(A_{n,\mathbf u}\) only for \(j=0\).

The elements \(x,y,w\) are irreducible. In a domain graded by a
lattice, the two factors of a homogeneous element are homogeneous.
For this fact, compare the minimum and maximum weights in each
factor with a translation-invariant total order on the lattice.
The extremes of a product are the sums of the corresponding extremes,
since the domain has no zero divisors. If the product has only one
weight, both factors have only one. By \eqref{weightspace}, each
factor of \(x,y\), or \(w\) is then a reduced monomial times a
polynomial in \(z\). Reducing the product can only introduce
nonnegative powers of \(P_{\mathbf u}(z)\) into its coefficient.
The product has constant coefficient in its reduced expression,
so both polynomial factors are constants and no reduction has
occurred. The unreduced monomials therefore multiply to a single
variable, making one of them constant.

Equation \eqref{weightspace} also gives divisibility by \(x\) if
\(\ell>0\), by \(y\) if \(\ell<0\), and by \(w\) if \(k>0\).
An irreducible semi-invariant divisible by one of those variables
is associated to it. Thus the functionals \(\ell,-\ell,k\), respectively,
isolate the classes of \(x,y,w\). Every remaining irreducible
semi-invariant has weight zero, which cannot be positive for any
linear functional. Thus the three isolated weights are constant throughout the family for each fixed exponent.

The affine quotient morphism is projection to \(z\). Its fiber
over \(\zeta\notin S_{\mathbf u}\) has \(x^ny=P_{\mathbf u}(\zeta)\ne0\)
and is isomorphic to \(\G_m\times\A^1\), using \(x,w\) as
coordinates. Over \(\zeta\in S_{\mathbf u}\), its underlying reduced
space is the union of the two distinct planes \(x=0\) and \(y=0\)
in \(\A^3_{x,y,w}\). Thus \(S_{\mathbf u}\) is intrinsically
the set of points over which the affine quotient has a reducible
fiber.

Suppose that an automorphism of \(X_r\) conjugates \(T_{m,\mathbf v}\)
to \(T_{n,\mathbf u}\). By \eqref{isom} it gives an isomorphism between
the two original cylinders intertwining the actions up to an
isomorphism of the acting tori.

Conjugation identifies the character lattices and carries the
association classes of irreducible isolated semi-invariants to one
another. Indeed, pullback preserves irreducibility and units, and
the linear functional that isolates a weight transports along the
lattice isomorphism. In each configuration there is exactly one
collinear pair of isolated weights. For exponent $n$ it is
$(1,0),(-n,0)$. The indices of the cyclic subgroups generated by these
two vectors in the rank-one lattice on their common line form the
unordered multiset $\{1,n\}$. These indices are preserved by a lattice
isomorphism, so $\{1,m\}=\{1,n\}$ and $m=n$.

The conjugating isomorphism also induces an isomorphism of the
affine quotients and takes fibers to fibers. Every automorphism
of the affine line is affine, so the reducible fibers give an
affine equivalence \(S_{\mathbf v}\simeq S_{\mathbf u}\).
Lemma~\ref{conf} gives $\mathbf v=\mathbf u$.
Conversely, identical indices and parameters give the same subgroup.
This completes the proof of Theorem~\ref{main}.

\end{document}